\documentclass[hidelinks,nohypdvips,onefignum,onetabnum]{siamart251216}
\usepackage[T1]{fontenc}
\usepackage{lmodern}
\usepackage{amsfonts,amssymb,mathtools}
\usepackage{booktabs,array,enumitem,microtype}
\newsiamremark{example}{Example}
\newsiamremark{remark}{Remark}

\newcommand{\R}{\mathbb R}
\newcommand{\C}{\mathbb C}
\newcommand{\Q}{\mathbb Q}
\newcommand{\ii}{\mathrm i}
\newcommand{\rank}{\operatorname{rank}}

\newcommand{\RC}{\mathsf{RobustControllability}}
\newcommand{\UC}{\mathsf{UncontrollableCompletion}}
\newcommand{\SAT}{\mathsf{Positive\text{-}1\text{-}in\text{-}3\text{-}SAT}}

\headers{Rank Loss in Controllability Pencils}{Y. Zhang and Y. Zhang}
\title{On the Complexity of Rank Loss in Structured Completions of Controllability Pencils}
\author{Yuan Zhang\thanks{School of Automation, Beijing Institute of Technology,
Beijing 100081, China (\email{zhangyuan14@bit.edu.cn},
\email{1120243607@bit.edu.cn}).
\funding{Both authors gratefully acknowledge support from
the National Key Research and Development Program of China under grant
2025YFA1018800, the National Natural Science Foundation of China under grant
62373059, and the Beijing Institute of Technology Research Fund Program for
Young Scholars.}}
\and Yibo Zhang\footnotemark[1]}
\hypersetup{pdftitle={On the Complexity of Rank Loss in Structured Completions of Controllability Pencils},
pdfauthor={Yuan Zhang and Yibo Zhang}}

\begin{document}
\maketitle

\begin{abstract}
Given a partially specified pair of matrices, we ask whether its controllability
pencil admits a completion that loses row rank at some finite spectral parameter.
Equivalently, we ask whether an uncontrollable pair belongs to the prescribed
entrywise family. We prove that the complementary robust full-row-rank problem is
coNP-hard for independent unrestricted real entries and complete for
\(\operatorname{co}\exists\R\) for independent real entries in rational intervals.
Both hardness results hold with a prescribed state matrix made of identical
two-dimensional rotation blocks, with at most one uncertain entry per input column;
an augmentation transfers them to families with a prescribed input matrix.
For independent unrestricted complex entries, we give a deterministic
polynomial-time algorithm. It prunes impossible supports of a left null vector over
\(\Q(\ii)(\lambda)\) and tests the finitely many algebraic parameters at which the
pruning certificates can fail. The reductions and the algorithm identify the role
of the scalar domain: a real entry must satisfy two real constraints in one complex
column equation, whereas an unrestricted complex entry can solve that equation
whenever its coefficient is nonzero.
\end{abstract}


\section{Introduction}\label{sec:intro}

Let \(A\in\mathbb F^{n\times n}\) and \(B\in\mathbb F^{n\times m}\) have prescribed
entries in some positions and independent unknown entries in the others. We study
the completion problem
\begin{equation}\label{eq:opening}
 \text{find an admissible }(A,B)\text{ and }\lambda\in\C
 \quad\text{such that}\quad
 \rank[\,A-\lambda I\ \ B\,]<n.
\end{equation}
The coefficient of \(\lambda\) is fixed. The structure is imposed on the constant
coefficient by specifying individual entries and their domains. This is a
rank-deficient completion problem for a rectangular matrix pencil, with the spectral
parameter also unknown. By the Popov--Belevitch--Hautus (PBH) criterion
\cite{hautus}, its complement asks whether every completed pair is controllable.
We use both formulations: the pencil describes the algebraic problem, and
controllability provides its interpretation in systems theory.

The distinction between rank at a particular parameter and normal rank matters
here. Every pencil \([A-\lambda I\ B]\) has normal row rank \(n\), because
\(\det(A-\lambda I)\) is a nonzero polynomial. Nevertheless, its row rank may drop
at a finite value of \(\lambda\). Thus \eqref{eq:opening} concerns a finite
eigenvalue of a full-normal-row-rank pencil, rather than a completion with deficient
normal rank. The leading coefficient \([-I\ 0]\) also has full row rank, so there
is no rank loss at infinity. These distinctions place the problem within the
spectral analysis of rectangular pencils \cite{vandooren}.

\subsection{Matrix completion and nearness problems}

Prescribing entries while asking for an additional matrix property is the basic
setting of matrix completion \cite{johnson}. Rank-constrained completion has close
connections with other algebraic problems, including tensor rank
\cite{derksen}. In \eqref{eq:opening}, the target is the loss of just one row rank
at some \(\lambda\), and the coefficient of \(\lambda\) has the particular form
\([-I\ 0]\). These restrictions are essential; results about general minimum-rank
completion do not by themselves settle this problem.

There is a related feasibility question in matrix nearness problems. Higham's
survey \cite{higham} and the recent survey of Noferini and Poloni
\cite{noferinipoloni} study distances to matrix sets defined by algebraic or
spectral properties. Here the target set is
\begin{equation}\label{eq:badset}
 \mathcal U=\{(A,B):\rank[\,A-\lambda I\ \ B\,]<n
                   \text{ for some }\lambda\in\C\},
\end{equation}
and the question is whether a prescribed coordinate affine space, or a real box,
intersects \(\mathcal U\). We therefore study the feasibility component of a
structured distance problem. We do not minimize a norm of the completion.

For unrestricted complex perturbations of both coefficient matrices, Eising's
formula \cite{eising} gives the spectral-norm distance to uncontrollability as
\begin{equation}\label{eq:eising}
 \min_{\lambda\in\C}\sigma_n([\,A-\lambda I\ \ B\,]).
\end{equation}
Algorithms for this problem were developed by Gu \cite{gu}, Burke, Lewis, and
Overton \cite{burke}, Gu et al.\ \cite{guetal}, and Mitchell \cite{mitchell}.
Entry constraints remove the freedom used in the singular-value formula.
Structured observability radii \cite{bianchin} and the hardness of real structured
controllability radii \cite{zhangradius} illustrate the effect of such constraints.
The latter work allows general affine parameterizations. Our hardness results
retain independent parameters, each occurring in exactly one matrix position.
They also prove that computing a real structured controllability radius is
NP-hard even for this coordinate structure: Corollary~\ref{cor:radius} gives
an explicit reduction for both the Frobenius and spectral norms.
Conversely, our complex algorithm decides feasibility with no perturbation bound;
it is not an algorithm for a norm-constrained structured radius.

\subsection{Related rank conditions}

A zero/free pattern is structurally controllable if it has a controllable
realization; in that case, almost every realization is controllable
\cite{lin}. Strong structural controllability replaces this generic quantifier by
a universal one, originally for zero/nonzero patterns \cite{mayeda}. Extensions
with zero, nonzero, and arbitrary entries admit graph-theoretic tests \cite{jia}.
Perturbation-tolerant structural controllability combines generic nominal data with
prescribed perturbation positions \cite{ptsc}. Our specified entries are numerical
constants, so their exact values, as well as the pattern, enter the decision.

For interval matrices, robust nonsingularity is already computationally difficult
\cite{poljakrohn,nemirovskii,rohn}. These problems form part of the broader
complexity theory of systems and control \cite{blondeltsitsiklis}.
Taking \(A=0\) in \eqref{eq:opening} recovers singular completion of a square
interval matrix \(B\). Allowing a nonzero fixed \(A\) yields a stronger lower bound:
the complementary problem becomes complete for the existential theory of the
reals.

\subsection{Data informativity with structural priors}

Partial knowledge of system matrices also arises in data-driven analysis.
For exact input--state data from a discrete-time linear system, let \(X_-\) and
\(X_+\) collect the states before and after each observed transition, and let
\(U_-\) collect the corresponding inputs. If \(\mathcal F\) describes the prior
knowledge of \((A,B)\), the jointly consistent systems form
\begin{equation}\label{eq:dataprior}
 \Sigma_{D,\mathcal F}
 =\{(A,B)\in\mathcal F:X_+=AX_-+BU_-\}.
\end{equation}
Cao, Wang, and You \cite{caoinformativity} study data informativity when individual
matrix entries are known, using selection matrices to parameterize this set.
Informativity for controllability requires every pair in
\(\Sigma_{D,\mathcal F}\) to be controllable. Zhang et al.\ \cite{zhanginformativity}
distinguish this strong notion from weak informativity, which requires only one
controllable pair, and treat structural priors given by affine constraints.
Property-based prior knowledge, such as stabilizability or controllability itself,
has also been used for data-driven stabilization \cite{prior}.

Our unrestricted-real model is a special case of strong informativity with known
entries: the zero trajectory \(X_-=X_+=0\), \(U_-=0\) imposes no additional
restriction, so \(\Sigma_{D,\mathcal F}=\mathcal F\). Consequently, our reduction
proves coNP-hardness of deciding informativity for controllability in the
partially known parameter setting, and NP-hardness of deciding its failure;
Remark~\ref{rem:informativity} makes the reduction explicit. Thus a rank
characterization for all admissible parameters need not yield a polynomial-time
test. The distinction is between evaluating the rank of one numerical matrix
and verifying a rank condition throughout a structured family. Our results
concern this universal verification problem, not weak informativity.

\subsection{Results and proof structure}

Table~\ref{tab:summary} states the complexity of the universal full-row-rank
condition. The input is rational in the two real models and Gaussian-rational in
the complex model. Complexity is measured in the Turing bit model.

\begin{table}[t]
\centering
\caption{Complexity of full row rank for every admissible completion and every
finite \(\lambda\in\C\), equivalently robust controllability.}
\label{tab:summary}
\small
\begin{tabular}{@{}>{\raggedright\arraybackslash}p{0.25\linewidth}>{\raggedright\arraybackslash}p{0.29\linewidth}>{\raggedright\arraybackslash}p{0.36\linewidth}@{}}
\toprule
Domain of each unknown entry & Complexity & Restriction or algorithm \\
\midrule
\(\R\) & coNP-hard; in \(\operatorname{co}\exists\R\)
& Prescribed rotation-block \(A\); one free entry per uncertain column of \(B\). \\
Rational closed real interval & \(\operatorname{co}\exists\R\)-complete
& Same restriction; every nontrivial interval is \([1/2,2]\). \\
\(\C\) & \(\mathsf P\)
& Support pruning and exact tests at exceptional algebraic parameters. \\
\bottomrule
\end{tabular}
\end{table}

For real entries, the reduction uses only the eigenvalues \(\pm\ii\) of a fixed
matrix. Splitting one complex null-vector equation into its real and imaginary
parts enforces a Boolean constraint. Interval entries allow a related construction
to encode bounded addition and inversion, yielding
\(\operatorname{co}\exists\R\)-completeness. Neither proof relies on a parameter
appearing in two different positions.

For complex entries, a column equation can be satisfied by one free entry whenever
its null-vector coefficient is nonzero. This observation leads to a pruning
procedure that determines a feasible support without enumerating supports.
Running it over \(\Q(\ii)(\lambda)\) handles generic parameters. Rational-function
certificates leave only a polynomial number of exceptional algebraic parameters,
which are tested exactly. This gives a bit-complexity result, rather than only a
count of arithmetic operations over \(\C\).

Section~\ref{sec:model} gives the model and an augmentation that transfers
uncertainty from \(B\) to \(A\). Sections~\ref{sec:real} and \ref{sec:interval}
prove the real and interval lower bounds. Section~\ref{sec:complex} gives the
complex algorithm. Section~\ref{sec:discussion} discusses the relation to
structured distance problems and the unresolved real case.

\section{Completion model and complexity conventions}\label{sec:model}

Consider the continuous-time system
\begin{equation}\label{eq:system}
       \dot x=Ax+Bu,
       \qquad A\in\mathbb F^{n\times n},\quad
       B\in\mathbb F^{n\times m},
\end{equation}
where \(\mathbb F\) is \(\R\) or \(\C\). A partial pair specifies some entries and
assigns an independent scalar to every remaining position. Distinct free positions
never share a parameter. No coupled-parameter model is used in the results below.

We use three input models.
\begin{description}[leftmargin=2.7cm,style=nextline]
\item[Unrestricted real.] Fixed entries are rational and free entries range over
\(\R\).
\item[Real interval.] Fixed entries and finite interval endpoints are rational; each
free real entry ranges independently in its stated closed interval. Allowing fixed
Gaussian-rational entries does not change the upper bound or the hardness result.
\item[Unrestricted complex.] Fixed entries lie in \(\Q(\ii)\) and free entries range
independently over \(\C\).
\end{description}
Finite encodings are necessary for Turing complexity. Algebraic fixed constants could
also be admitted with their standard exact encodings; rational data keep the statement
simple.

The PBH criterion \cite{hautus} gives a left-null-vector formulation of \eqref{eq:opening}:
\begin{equation}\label{eq:pbh}
\begin{aligned}
 (A,B)\text{ is uncontrollable}
 &\quad\Longleftrightarrow\quad
 \exists\lambda\in\C,\ \exists\,0\ne w\in\C^{1\times n}:\\
 &\hspace{4em} w(A-\lambda I)=0,\qquad wB=0.
\end{aligned}
\end{equation}
We write left eigenvectors as row vectors, without a conjugate transpose. Even for real
\(A\) and \(B\), the PBH eigenvalue and witness may be nonreal.

The decision problem \(\RC_{\mathbb F}\) asks whether every admissible completion is
controllable. Its complement \(\UC_{\mathbb F}\) asks whether an uncontrollable
completion exists. Hardness is under polynomial-time many-one reductions. We use
\(\exists\R\) for the class of problems polynomial-time reducible to existential
sentences over the ordered real field; \(\operatorname{co}\exists\R\) is its
complement; see \cite{etrcompendium} for background. Since \(\mathsf{NP}\subseteq\exists\R\),
\(\operatorname{coNP}\subseteq\operatorname{co}\exists\R\).

The following field-independent augmentation will repeatedly transfer uncertainty from
the input matrix to the state matrix.

\begin{lemma}[Input-integrator augmentation]\label{lem:augmentation}
For \(F\in\mathbb F^{n\times n}\) and \(G\in\mathbb F^{n\times m}\), define
\begin{equation}\label{eq:augmentation}
 \widehat A=\begin{pmatrix}F&G\\0&0\end{pmatrix},
 \qquad
 \widehat B=\begin{pmatrix}0\\I_m\end{pmatrix}.
\end{equation}
Then \((\widehat A,\widehat B)\) is controllable if and only if \((F,G)\) is
controllable. Entrywise independence and interval bounds in \(G\) are preserved in the
upper-right block of \(\widehat A\).
\end{lemma}

\begin{proof}
Let \([w,v]\) be a left PBH witness for the augmented pair. The equation
\([w,v]\widehat B=0\) gives \(v=0\), and
\[
 [w,0]\widehat A=[wF,wG]=\lambda[w,0]
\]
is equivalent to \(wF=\lambda w\) and \(wG=0\). This also covers
\(\lambda=0\), since no division by \(\lambda\) is used.
\end{proof}

\section{Unrestricted real completions: coNP-hardness}\label{sec:real}

The first result concerns unspecified entries that may take arbitrary real values. Its
source problem is positive 1-in-3 satisfiability, also called monotone exact-one
3-SAT. An instance has Boolean variables \(x_1,\ldots,x_p\) and clauses
\[
 C_\ell=(x_{a_\ell},x_{b_\ell},x_{c_\ell}),
 \qquad \ell=1,\ldots,q,
\]
with three distinct positive literals in every clause. A clause is satisfied when
exactly one variable equals one:
\begin{equation}\label{eq:oneinthree}
 x_j\in\{0,1\},\qquad
 x_{a_\ell}+x_{b_\ell}+x_{c_\ell}=1.
\end{equation}
The problem is NP-complete by Schaefer's classification \cite{schaefer}. The
restriction to positive literals remains NP-complete.

For example, the clauses \((x_1,x_2,x_3)\) and \((x_1,x_2,x_4)\) are satisfied by
\((1,0,0,0)\). In contrast, taking all four triples of three variables from
\(x_1,x_2,x_3,x_4\) is impossible: summing the four exact-one equations gives
\(3(x_1+x_2+x_3+x_4)=4\). The real assignment \(x_j=1/3\) satisfies the linear
clause equations, so a reduction must enforce Booleanity as well as the clauses.

\subsection{The fixed state matrix and the variable gadget}

Let
\[
 J=\begin{pmatrix}0&-1\\1&0\end{pmatrix},
 \qquad A_\star=I_{3p+1}\otimes J.
\]
Label its \(2\)-dimensional blocks by
\[
 0,\quad X_j,R_j,U_j\quad (j=1,\ldots,p).
\]
Block \(0\) is a reference block, and \(X_j,R_j,U_j\) belong to variable \(x_j\).
For a block label \(T\), let \(e_{T,1},e_{T,2}\) be its two standard basis columns.
Since \([a,b]J=[b,-a]\), every nonzero left eigenvector of \(A_\star\) has
eigenvalue \(\lambda\in\{\ii,-\ii\}\), with blocks
\begin{equation}\label{eq:realblocks}
 0:[z_0,\lambda z_0],\quad X_j:[z_j,\lambda z_j],\quad
 R_j:[r_j,\lambda r_j],\quad U_j:[u_j,\lambda u_j].
\end{equation}
The reference coordinate supplies a common scale. The \(X_j\) coordinate will
encode a truth value, and \(R_j,U_j\) enforce that it is Boolean.

Introduce two independent real free entries \(\eta_j,\xi_j\) for variable \(x_j\).
Add four columns to the input matrix \(G\):
\begin{align}
 g_j^{(1)}&=\eta_j e_{0,1}-e_{X_j,1},
 &g_j^{(2)}&=e_{R_j,1}-e_{X_j,1}-e_{0,2},\label{eq:realcols12}\\
 g_j^{(3)}&=e_{U_j,1}-e_{0,2}+e_{X_j,2},
 &g_j^{(4)}&=\xi_j e_{R_j,1}+e_{U_j,1}.\label{eq:realcols34}
\end{align}
The equations \(wg_j^{(k)}=0\) become
\begin{align}
 \eta_jz_0-z_j&=0,&
 r_j-z_j-\lambda z_0&=0,\label{eq:realeqs12}\\
 u_j-\lambda z_0+\lambda z_j&=0,&
 \xi_jr_j+u_j&=0.\label{eq:realeqs34}
\end{align}
If \(z_0=0\), these equations successively force \(z_j=r_j=u_j=0\) for all
\(j\), contradicting \(w\ne0\). Hence \(z_0\ne0\), and we may set
\(\theta_j=z_j/z_0\). Equations \eqref{eq:realeqs12}--\eqref{eq:realeqs34} give
\[
 \theta_j=\eta_j\in\R,\qquad
 r_j=(\theta_j+\lambda)z_0,
 \qquad u_j=\lambda(1-\theta_j)z_0,
\]
and therefore
\begin{equation}\label{eq:realcentral}
 \xi_j\theta_j+\lambda(\xi_j+1-\theta_j)=0.
\end{equation}
Both coefficients in \eqref{eq:realcentral} are real. Since
\(\lambda=\pm\ii\), its real and imaginary parts imply
\[
 \xi_j\theta_j=0,\qquad \xi_j+1-\theta_j=0.
\]
Thus
\begin{equation}\label{eq:booleandeduced}
 \theta_j\in\{0,1\},\qquad
 \eta_j=\theta_j,\qquad \xi_j=\theta_j-1.
\end{equation}
Notice that \(\eta_j\) and \(\xi_j\) are independent free entries. Their relation in
\eqref{eq:booleandeduced} is deduced from the existence of a PBH witness; it is not an
imposed parameter coupling.

For a clause \(C_\ell=(x_a,x_b,x_c)\), add the fixed column
\begin{equation}\label{eq:clausecolumn}
        g_\ell^C=-e_{0,1}+e_{X_a,1}+e_{X_b,1}+e_{X_c,1}.
\end{equation}
Then \(wg_\ell^C=0\) is precisely
\(\theta_a+\theta_b+\theta_c=1\).

\paragraph{Assembly of the partial pair.}
For a formula \(\Phi\) with \(p\) variables and \(q\) clauses, set
\begin{equation}\label{eq:pairconstruction}
 (A,B)=(A_\star,G_\Phi),\qquad n=6p+2,\qquad m=4p+q.
\end{equation}
Order the state blocks as \(0,X_1,R_1,U_1,\ldots,X_p,R_p,U_p\).
Columns \(4j-3,\ldots,4j\) of \(G_\Phi\) are the four columns in
\eqref{eq:realcols12}--\eqref{eq:realcols34}; column \(4p+\ell\) is the clause
column \eqref{eq:clausecolumn}. All omitted entries are fixed zeros. There are
\(2p\) independent unknown entries, with at most one per column, and the
construction has polynomial encoding length.

\begin{theorem}\label{thm:realhard}
Robust controllability with independent unrestricted real entries is coNP-hard. The
result holds when \(A=A_\star\) is completely specified, all uncertainty is in
\(B=G\), and every fixed entry belongs to \(\{-1,0,1\}\). For \(p\) variables and
\(q\) clauses the construction has \(6p+2\) states, \(4p+q\) inputs, and \(2p\)
free entries.
\end{theorem}

\begin{proof}
If \(\theta\) satisfies the source instance, set
\(\eta_j=\theta_j\), \(\xi_j=\theta_j-1\), \(\lambda=\ii\), \(z_0=1\), and
\[
 z_j=\theta_j,\qquad r_j=\theta_j+\ii,\qquad
 u_j=\ii(1-\theta_j).
\]
The vector defined by \eqref{eq:realblocks} is nonzero and satisfies
\(wA_\star=\ii w\). The four variable equations and every clause equation hold, so
\(wG=0\); this completion is uncontrollable.

Conversely, an uncontrollable real completion has a PBH witness with
\(\lambda=\pm\ii\). The preceding calculation gives the Boolean values
\(\theta_j=z_j/z_0\), and each clause column imposes its exact-one equation. Hence
the source instance is satisfiable. We have a polynomial reduction
\[
 \Phi\in\SAT
 \quad\Longleftrightarrow\quad
 \exists\text{ an uncontrollable real completion of }(A_\star,G).
\]
The complementary map reduces positive 1-in-3 UNSAT to robust controllability.
\end{proof}

\begin{remark}[Hardness of data informativity]\label{rem:informativity}
Consider controllability informativity with partially known entries as in
Cao, Wang, and You \cite{caoinformativity}. Given the family
\(\mathcal F_\Phi=\{(A_\star,G_\Phi(\eta,\xi)):\eta,\xi\in\R^p\}\)
in Theorem~\ref{thm:realhard}, specify its fixed entries as the prior and take
one observed transition \(x(0)=x(1)=0\), \(u(0)=0\). These are valid data for
every pair in the family, and the jointly consistent set is exactly
\(\mathcal F_\Phi\). The theorem gives
\[
 \Phi\in\SAT
 \quad\Longleftrightarrow\quad
 \Sigma_{D,\mathcal F_\Phi}\not\subseteq\Sigma_{\rm cont},
\]
where \(\Sigma_{\rm cont}\) denotes the set of controllable pairs.
Thus deciding noninformativity is NP-hard and deciding informativity is
coNP-hard under polynomial-time many-one reductions. Equivalently, the latter
task is NP-hard under polynomial-time Turing reductions: a single informativity
query, with its answer reversed, decides the source instance. The coNP-hard
formulation keeps the yes/no orientation explicit. The same conclusion applies
to strong informativity with affine priors in \cite{zhanginformativity}, since
known entries are a special case of such priors. It does not assert hardness of
weak informativity for controllability.
\end{remark}

\begin{example}[An explicit instance of the reduction]\label{ex:realreduction}
Consider the positive 1-in-3 SAT instance consisting of the single clause
\[
 \Phi=(x_1,x_2,x_3).
\]
Thus \(p=3\) and \(q=1\).  The reduction produces
\[
 A_\Phi=I_{10}\otimes J\in\R^{20\times20},
 \qquad G_\Phi\in\R^{20\times13},
\]
with the two-dimensional blocks ordered as
\[
 0,X_1,R_1,U_1,X_2,R_2,U_2,X_3,R_3,U_3.
\]
Writing the columns of \(G_\Phi\) in the order
\[
 g_1^{(1)},\ldots,g_1^{(4)},
 g_2^{(1)},\ldots,g_2^{(4)},
 g_3^{(1)},\ldots,g_3^{(4)},g_1^C,
\]
gives the following completely explicit sparse description:
\begin{center}
\small
\begin{tabular}{@{}cl@{}}
\toprule
Column & Nonzero entries, expressed in the standard basis \\
\midrule
\(g_1^{(1)}\) & \(\eta_1e_{0,1}-e_{X_1,1}\) \\
\(g_1^{(2)}\) & \(e_{R_1,1}-e_{X_1,1}-e_{0,2}\) \\
\(g_1^{(3)}\) & \(e_{U_1,1}-e_{0,2}+e_{X_1,2}\) \\
\(g_1^{(4)}\) & \(\xi_1e_{R_1,1}+e_{U_1,1}\) \\
\(g_2^{(1)}\) & \(\eta_2e_{0,1}-e_{X_2,1}\) \\
\(g_2^{(2)}\) & \(e_{R_2,1}-e_{X_2,1}-e_{0,2}\) \\
\(g_2^{(3)}\) & \(e_{U_2,1}-e_{0,2}+e_{X_2,2}\) \\
\(g_2^{(4)}\) & \(\xi_2e_{R_2,1}+e_{U_2,1}\) \\
\(g_3^{(1)}\) & \(\eta_3e_{0,1}-e_{X_3,1}\) \\
\(g_3^{(2)}\) & \(e_{R_3,1}-e_{X_3,1}-e_{0,2}\) \\
\(g_3^{(3)}\) & \(e_{U_3,1}-e_{0,2}+e_{X_3,2}\) \\
\(g_3^{(4)}\) & \(\xi_3e_{R_3,1}+e_{U_3,1}\) \\
\bottomrule
\end{tabular}
\end{center}
and the last, fixed clause column is
\[
 g_1^C=-e_{0,1}+e_{X_1,1}+e_{X_2,1}+e_{X_3,1}.
\]
For the satisfying Boolean assignment
\(\theta=(1,0,0)\), complete the six free entries by
\[
 (\eta_1,\eta_2,\eta_3)=(1,0,0),
 \qquad
 (\xi_1,\xi_2,\xi_3)=(0,-1,-1).
\]
Taking \(\lambda=\ii\) and \(z_0=1\), the construction in the proof gives the
nonzero row vector whose successive two-dimensional blocks are
\[
\begin{aligned}
w={}&\bigl([1,\ii]\mid[1,\ii]\mid[1+\ii,-1+\ii]\mid[0,0]\\
&\qquad\mid[0,0]\mid[\ii,-1]\mid[\ii,-1]
\mid[0,0]\mid[\ii,-1]\mid[\ii,-1]\bigr).
\end{aligned}
\]
Because every block \([a,\ii a]\) is a left eigenvector of \(J\) for
\(\ii\), one has \(wA_\Phi=\ii w\).  The four columns associated with each
variable annihilate \(w\); for example, for \(x_2\) their scalar equations are
\[
 0-0=0,\qquad \ii-0-\ii=0,\qquad
 \ii-\ii+0=0,\qquad -\ii+\ii=0.
\]
The clause column also annihilates \(w\), since
\[
 wg_1^C=-z_0+z_1+z_2+z_3=-1+1+0+0=0.
\]
Hence \(wG_\Phi=0\), so this real completion is uncontrollable.  Conversely,
any uncontrollable completion of this constructed pair yields
\(\theta_j\in\{0,1\}\) and
\(\theta_1+\theta_2+\theta_3=1\); it therefore recovers exactly a satisfying
assignment of \(\Phi\).  This is the equivalence used in
Theorem~\ref{thm:realhard} in a concrete instance.
\end{example}

\begin{example}[One-variable Boolean gadget]\label{ex:realgadget}
For one variable and no clause columns, order the blocks as \(0,X,R,U\). The
state and input matrices are
\[
A=\operatorname{diag}(J,J,J,J),\qquad
B=G=\begin{pmatrix}
 \eta&0&0&0\\
 0&-1&-1&0\\
 -1&-1&0&0\\
 0&0&1&0\\
 0&1&0&\xi\\
 0&0&0&0\\
 0&0&1&1\\
 0&0&0&0
\end{pmatrix}.
\]
The row pairs \((1,2),(3,4),(5,6),(7,8)\) of \(B\) correspond respectively to
\(0,X,R,U\).  For \(\lambda=\ii\) and \(z_0=1\), the two possible Boolean
completions and the resulting first coordinates of the eigenvector blocks are
\[
\begin{array}{c|cc|ccc}
\theta & \eta & \xi & z & r & u\\ \hline
0&0&-1&0&\ii&\ii\\
1&1& 0&1&1+\ii&0
\end{array}
\]
(the second coordinate in each block is \(\ii\) times its first coordinate).
For instance, the first row says that the completion \((\eta,\xi)=(0,-1)\)
has the PBH witness
\[
 w=([1,\ii]\mid[0,0]\mid[\ii,-1]\mid[\ii,-1]),
 \qquad wA=\ii w,\quad wB=0.
\]
Since \(A_\star^2=-I\), controllability is equivalent to full rank of
\([G\ A_\star G]\). Direct expansion gives
\[
 \det\!\bigl[\,G\ \ A_\star G\,\bigr]
   =\eta^2\xi^2+(\xi+1-\eta)^2.
\]
For real \(\eta,\xi\), this vanishes exactly at
\((\eta,\xi)=(0,-1)\) and \((1,0)\), the two Boolean values encoded in
\eqref{eq:booleandeduced}.
\end{example}

Applying Lemma~\ref{lem:augmentation} gives the restriction with fixed
input matrix.

\begin{corollary}\label{cor:realfixedB}
The unrestricted-real problem remains coNP-hard when \(B\) is completely specified
and only independent entries of \(A\) are free. In the constructed family
\[
 \widehat A=\begin{pmatrix}A_\star&G\\0&0\end{pmatrix},
 \qquad \widehat B=\begin{pmatrix}0\\I\end{pmatrix},
\]
every completion satisfies \(\widehat A^3=-\widehat A\). Its characteristic
polynomial is \(t^m(t^2+1)^{3p+1}\), by the block triangular form, and is therefore
independent of the uncertain entries.
\end{corollary}

The unrestricted-real problem also lies in \(\operatorname{co}\exists\R\). Indeed,
write \(w=u+\ii v\) and \(\lambda=\alpha+\ii\beta\) in \eqref{eq:pbh}, split real
and imaginary parts, and impose
\(\sum_i(u_i^2+v_i^2)=1\). This gives polynomially many quadratic equations over
the real free entries. The gap between this upper bound and coNP-hardness is not
closed here.

\section{Real interval completions}\label{sec:interval}

Bounding the real variables changes what the family can encode. The complementary
problem now asks whether a compact box contains a completion and PBH witness solving a
quadratic system. This gives an upper bound in the existential theory of the reals. A separate
reduction is needed to prove completeness.

\begin{proposition}\label{prop:intervalupper}
For rational interval endpoints and rational or Gaussian-rational fixed entries,
interval uncontrollable completion belongs to \(\exists\R\). Consequently, interval
robust controllability belongs to \(\operatorname{co}\exists\R\).
\end{proposition}

\begin{proof}
Let \(\theta\) list the real interval entries. Write
\(A(\theta)=A_R(\theta)+\ii A_I\),
\(B(\theta)=B_R(\theta)+\ii B_I\),
\(w=u+\ii v\), and \(\lambda=\alpha+\ii\beta\). Here \(A_I\) and \(B_I\)
contain only the fixed imaginary parts, because all interval parameters are real.
The PBH equations become
\begin{align*}
 uA_R(\theta)-vA_I-\alpha u+\beta v&=0,&
 uA_I+vA_R(\theta)-\beta u-\alpha v&=0,\\
 uB_R(\theta)-vB_I&=0,&uB_I+vB_R(\theta)&=0.
\end{align*}
Add \(\sum_i(u_i^2+v_i^2)=1\) and the linear inequalities describing each interval.
The result is an existential real formula of polynomial size and degree at most two.
\end{proof}

For the matching lower bound we use ETR-INV, introduced as a restricted complete
problem for \(\exists\R\) by Abrahamsen, Adamaszek, and Miltzow
\cite{etrinv}. Its variables \(x_1,\ldots,x_q\) lie in \([1/2,2]\), and every
constraint has one of the forms
\begin{equation}\label{eq:etrinv}
 x_a=1,\qquad x_a+x_b=x_c,\qquad x_ax_b=1.
\end{equation}
Deciding feasibility is \(\exists\R\)-complete \cite{etrinv}.

Given an ETR-INV instance with \(r\) inversion constraints, set
\[
 k=1+q+r,\qquad A_\circ=I_k\otimes J.
\]
Label the blocks by an anchor \(0\), a variable block \(j\) for every \(x_j\), and an
auxiliary block \(s\) for every inversion constraint. Let \(e_s,f_s\) select the
first and second coordinates of block \(s\). A left eigenvector of \(A_\circ\) at
\(\lambda=\ii\) has blocks
\begin{equation}\label{eq:intervalblocks}
             [z_s,\ii z_s],\qquad s=0,\ldots,k-1.
\end{equation}

Introduce an independent interval entry \(t_j\in[1/2,2]\) for each variable, and add
the column
\begin{equation}\label{eq:variablecolumninterval}
             d_j=t_j e_0-e_j.
\end{equation}
The equation \(wd_j=0\) gives \(z_j=t_jz_0\). For each constraint, add the
following columns:
\begin{align}
 x_a=1 &: & e_a-e_0,\label{eq:unitcol}\\
 x_a+x_b=x_c &: & e_a+e_b-e_c.\label{eq:addcol}
\end{align}
For an inversion constraint \(x_ax_b=1\), give it an auxiliary block \(s\), introduce
one independent interval entry \(\eta_s\in[1/2,2]\), and add
\begin{equation}\label{eq:invcols}
       e_s-e_0-f_b,\qquad \eta_s e_s-e_a-f_0.
\end{equation}
Only \(t_j\) in \eqref{eq:variablecolumninterval} and \(\eta_s\) in the second
column of \eqref{eq:invcols} are uncertain. Hence every input column contains at most
one interval entry.

\begin{lemma}\label{lem:intervalcorrect}
The ETR-INV instance is feasible if and only if some interval completion of
\((A_\circ,B_\circ)\) is uncontrollable.
\end{lemma}

\begin{proof}
The only eigenvalues of \(A_\circ\) are \(\ii\) and \(-\ii\). Since every matrix
in the construction is real, a PBH witness at \(-\ii\) conjugates to one at
\(\ii\). It is therefore sufficient to analyze \(\lambda=\ii\).

First observe that every nonzero PBH witness satisfying the variable and auxiliary
columns has \(z_0\ne0\). If \(z_0=0\), the variable columns force every
\(z_j=0\), and the first inversion column forces every auxiliary \(z_s=0\).

Normalize by \(z_0\). The variable columns give \(z_j/z_0=t_j\). The unit and
addition columns impose the first two types of constraints in \eqref{eq:etrinv}. For
an inversion constraint, the two columns in \eqref{eq:invcols} give
\[
 z_s=z_0+\ii z_b,\qquad
 \eta_s z_s=z_a+\ii z_0.
\]
After division by \(z_0\),
\[
        \eta_s(1+\ii t_b)=t_a+\ii.
\]
All interval entries are real, so equality of real and imaginary parts yields
\[
              \eta_s=t_a,\qquad \eta_st_b=1,
\]
and therefore \(t_at_b=1\).

Conversely, let \(x\) satisfy the ETR-INV instance. Set
\(t_j=x_j\), set \(\eta_s=x_a\) for the inversion \(x_ax_b=1\), and choose
\[
 z_0=1,\qquad z_j=x_j,\qquad z_s=1+\ii x_b.
\]
The vector in \eqref{eq:intervalblocks} is a nonzero PBH witness at \(\ii\). All
columns annihilate it, so the completion is uncontrollable.
\end{proof}

\begin{theorem}\label{thm:intervalcomplete}
Interval robust controllability is
\(\operatorname{co}\exists\R\)-complete. Hardness holds when \(A=A_\circ\) is
fixed, every uncertain entry lies in the common interval \([1/2,2]\), and at most one
uncertain entry occurs in each column of \(B\). It also holds when \(B\) is fixed and
all interval entries occur in \(A\).
\end{theorem}

\begin{proof}
Lemma~\ref{lem:intervalcorrect} is a polynomial-time reduction from ETR-INV to the
existence of an uncontrollable interval completion. This proves
\(\exists\R\)-hardness of the complementary problem; Proposition
\ref{prop:intervalupper} gives membership. Taking complements proves the first
claim. The fixed-input version follows from Lemma~\ref{lem:augmentation}, which
moves the interval entries of \(B_\circ\) into the upper-right block of an augmented
state matrix without changing their bounds or independence.
\end{proof}

\begin{example}[A concrete ETR-INV reduction]\label{ex:intervalreduction}
Consider
\[
 x_3=1,\qquad x_1+x_1=x_3,\qquad x_1x_2=1,\qquad
 x_1,x_2,x_3\in[1/2,2].
\]
It has the solution \((x_1,x_2,x_3)=(1/2,2,1)\). The construction uses the anchor,
three variable blocks, and one inversion block \(s\). Besides the three variable
columns \(t_je_0-e_j\), it adds
\[
 e_3-e_0,\qquad 2e_1-e_3,\qquad
 e_s-e_0-f_2,\qquad \eta_s e_s-e_1-f_0.
\]
Choose
\[
 (t_1,t_2,t_3,\eta_s)=(1/2,2,1,1/2),
 \qquad (z_0,z_1,z_2,z_3,z_s)=(1,1/2,2,1,1+2\ii).
\]
Then
\[
 z_s-z_0-\ii z_2=0,\qquad
 \eta_sz_s-z_1-\ii z_0=0,
\]
and all remaining columns vanish as well. Thus the satisfying real assignment
becomes an explicit uncontrollable interval completion.
\end{example}

There is also a shorter coNP-hardness transfer from interval matrix regularity. Given
a square interval matrix \(M\), take \(A=0\) and \(B=M\). Then
\[
 [B\ AB\ \cdots\ A^{n-1}B]=[M\ 0\ \cdots\ 0],
\]
so \((A,B)\) is controllable exactly when \(M\) is nonsingular. Since interval
regularity is coNP-complete \cite{poljakrohn,rohn}, interval robust controllability is
already coNP-complete under this severe restriction. Theorem
\ref{thm:intervalcomplete} gives a more precise classification of the general
interval problem: it is \(\operatorname{co}\exists\R\)-complete. Since
\(\mathrm{coNP}\subseteq\operatorname{co}\exists\R\), this completeness result
implies coNP-hardness under polynomial-time many-one reductions. It says more
than coNP-hardness alone: the problem also belongs to
\(\operatorname{co}\exists\R\) and is hard for every problem in that class;
membership in coNP is not asserted. The proof of
\(\operatorname{co}\exists\R\)-hardness uses left-eigenvector equations to
encode bounded real algebraic feasibility even at the fixed eigenvalue \(\ii\).

\section{Unrestricted complex completions}\label{sec:complex}

We now let every unspecified entry range independently over all of \(\C\). A free complex entry whose coefficient is nonzero can be
chosen to satisfy its entire complex column equation. The remaining constraints
come from columns whose free positions avoid the support of the PBH vector.

The real Boolean gadget illustrates the distinction. Over \(\R\),
\eqref{eq:realcentral} forces two real equations. Over \(\C\), for any
\(\theta_j\ne-\lambda\), one may choose
\[
             \xi_j=-\frac{\lambda(1-\theta_j)}{\theta_j+\lambda},
\]
so \(\theta_j\) is not forced into \(\{0,1\}\). The real hardness proof therefore
does not extend to complex completions.

\subsection{Support pruning at a fixed eigenvalue}

Set every free entry to zero and write
\[
             P(\lambda)=\bigl[\,A_0-\lambda I\ \ B_0\,\bigr]
             \in\Q(\ii)[\lambda]^{n\times(n+m)}.
\]
For column \(j\), let \(F_j\subseteq[n]\) be the set of row indices at which that
column has free entries. For \(S\subseteq[n]\), define
\begin{equation}\label{eq:JS}
       J(S)=\{j:F_j\cap S=\varnothing\},
       \qquad H_S(\lambda)=P(\lambda)_{S,J(S)}.
\end{equation}
If a PBH vector has exact support \(S\), every column outside \(J(S)\) contains a
free entry multiplied by a nonzero coordinate. Such a column can be satisfied
by choosing that entry. Columns in \(J(S)\) cannot be repaired this way,
and impose
\begin{equation}\label{eq:kernelcondition}
                w_S H_S(\lambda)=0.
\end{equation}

Fix an infinite extension field \(K\) of \(\Q(\ii)\) containing \(\lambda\).
Perform the following pruning procedure.
\begin{enumerate}[label=\textbf{P\arabic*.},leftmargin=1.4cm]
\item Initialize \(S=[n]\).
\item Compute the left kernel
\(L_S=\{v\in K^{1\times S}:vH_S(\lambda)=0\}\).
\item Compute
\begin{equation}\label{eq:prune}
       \Psi(S)=\{i\in S:\text{some }v\in L_S\text{ has }v_i\ne0\}.
\end{equation}
\item If \(\Psi(S)=S\), stop. Otherwise replace \(S\) by \(\Psi(S)\); stop if \(S=\varnothing\), and repeat otherwise.
\end{enumerate}

\begin{lemma}\label{lem:fixedlambda}
For fixed \(\lambda\), an uncontrollable complex completion exists at eigenvalue
\(\lambda\) if and only if the pruning procedure stops at a nonempty fixed point.
\end{lemma}

\begin{proof}
Suppose a witness has exact support \(T\subseteq S\). Since
\(J(S)\subseteq J(T)\), it satisfies \(w_SH_S(\lambda)=0\). Therefore every
coordinate in \(T\) belongs to \(\Psi(S)\). Pruning can never remove a coordinate of
an actual witness. If the process reaches the empty set, no witness exists.

Conversely, suppose \(S=\Psi(S)\ne\varnothing\). For every \(i\in S\), the kernel
\(L_S\) is not contained in the coordinate hyperplane \(v_i=0\). A vector space over
an infinite field cannot be the union of finitely many proper subspaces, so some
\(v\in L_S\) has \(v_i\ne0\) for every \(i\in S\). Extend \(v\) by zero outside
\(S\). It satisfies all columns in \(J(S)\). For every other column \(j\), choose
\(i\in F_j\cap S\); because \(v_i\ne0\), the free entry at \((i,j)\) can be set to
make that scalar column equation zero. Each such entry occurs in only one position,
so these choices never conflict. The resulting completion has a PBH witness.
\end{proof}

The fixed-eigenvalue test uses at most \(n\) kernel computations. No enumeration of
the \(2^n-1\) possible supports is needed.

\subsection{Reducing all eigenvalues to polynomially many tests}

Run the same pruning procedure symbolically over
\[
                    K=\Q(\ii)(\lambda).
\]
If it stops at a nonempty fixed point, Lemma~\ref{lem:fixedlambda} constructs a PBH
witness and free entries as rational functions of \(\lambda\). Specializing away from
the finitely many poles and zeros of the chosen nonzero coordinates gives an actual
complex completion, so robustness fails.

Suppose the symbolic procedure deletes every coordinate. At a stage with support
\(S\), a deleted coordinate \(i\) is zero on the left kernel of \(H_S\). By elementary
duality,
\begin{equation}\label{eq:columnspace}
       v_i=0\text{ for all }vH_S=0
       \quad\Longleftrightarrow\quad
       e_i\in\operatorname{col}_{K}H_S.
\end{equation}
Gaussian elimination provides a rational-function solution of
\(H_Sx=e_i\). Let \(d_{S,i}(\lambda)\ne0\) clear its denominators, and define
\begin{equation}\label{eq:Dpoly}
       D(\lambda)=\prod_{\text{symbolically deleted }(S,i)}d_{S,i}(\lambda).
\end{equation}
For every \(\lambda_0\) with \(D(\lambda_0)\ne0\), all the symbolic
column-space certificates specialize correctly. Induction over the pruning stages
then proves that the fixed-\(\lambda_0\) process also reaches the empty set. Hence an
uncontrollable completion can occur only at a root of \(D\).

To bound the exceptional set, let \(r=\rank_K H_S\), and choose an invertible
\(r\times r\) submatrix \(M\). Its columns form a basis of the column space of
\(H_S\). Since \(e_i\) belongs to that space, solving on the selected rows and
setting the other coefficients to zero gives a solution of \(H_Sx=e_i\).
Cramer's rule therefore permits \(d_{S,i}=\det M\), of degree at most
\(r\leq |S|\leq n\). Each coordinate is deleted only once. Hence
\begin{equation}\label{eq:degreebound}
                  \deg D\leq n^2.
\end{equation}
After clearing the rational input denominators, the coefficients of these minors
have polynomial bit length: each is a sum of products of at most \(n\) input
coefficients, with at most \(n!2^n\) terms. The product in \eqref{eq:Dpoly} has at
most \(n\) factors, so its coefficients also have polynomial bit length.
Fraction-free elimination \cite{bareiss} computes the required bases and
certificates within polynomial bit complexity.

Factor the square-free part of \(D\) over \(\Q(\ii)\). For each irreducible factor
\(p\), run the fixed-eigenvalue pruning procedure over the number field
\begin{equation}\label{eq:numberfield}
                  K_p=\Q(\ii)[\lambda]/(p).
\end{equation}
This simultaneously tests every conjugate root of \(p\): all rank and support
conditions are preserved by the field embeddings. Univariate factorization over a
number field and exact linear algebra in a polynomial-degree extension are
polynomial-time operations \cite{lll,landau}.

\begin{theorem}\label{thm:complexP}
With fixed entries in \(\Q(\ii)\) and independent unknown entries ranging over \(\C\),
robust controllability belongs to \(\mathsf P\).
\end{theorem}

\begin{proof}
Run symbolic pruning over \(\Q(\ii)(\lambda)\). A nonempty fixed point certifies a
rank-deficient completion. Otherwise construct \(D\) as in \eqref{eq:Dpoly}. Values with
\(D(\lambda)\ne0\) cannot support a PBH witness, and every root of \(D\) is covered by
one of the exact number-field tests \eqref{eq:numberfield}. Lemma
\ref{lem:fixedlambda} proves correctness of every test.

For complexity, write \(q=n+m\), let \(L\) bound the bit length of the input
coefficients, and let \(d=\deg D\leq n^2\). The symbolic phase makes at most \(n\)
row reductions of matrices of size at most \(n\times q\). There are at most \(d\)
irreducible exceptional factors, and each fixed-factor test makes at most \(n\) such
reductions over an extension of degree at most \(d\). Thus the algorithm performs
\(O((d+1)n)=O(n^3)\) rank or kernel computations, each on a matrix no larger than
\(n\times q\); classical elimination uses \(O(n^2q)\) field operations per
computation. Exact arithmetic and factorization have bit complexity polynomial in
\(n,m,L\), and \(d\). This is a polynomial bound; it is not intended as an optimized
implementation estimate.
\end{proof}

\begin{example}[Why exceptional eigenvalues must be checked]
Let
\[
 A=\begin{pmatrix}0&z\\1&0\end{pmatrix},\qquad
 B=\begin{pmatrix}0\\1\end{pmatrix},\qquad z\in\C.
\]
For \(S=\{1,2\}\), the second column of \([A-\lambda I\ B]\) is repairable because
it contains the free entry \(z\) in row 1. The remaining columns form
\[
       H_S(\lambda)=\begin{pmatrix}-\lambda&0\\1&1\end{pmatrix},
       \qquad \det H_S(\lambda)=-\lambda.
\]
Over \(\Q(\ii)(\lambda)\) the left kernel is zero, so generic pruning removes both
coordinates. One may take \(D(\lambda)=\lambda\), after discarding repeated
factors. At the exceptional value
\(\lambda=0\), the left kernel is spanned by \([1,0]\); choosing \(z=0\) satisfies the
repairable column and gives an uncontrollable completion. A generic-rank test alone
would miss this completion, while the exceptional-factor step finds it.
\end{example}

\begin{example}[A numerical trace of the complex algorithm]\label{ex:complextrace}
Consider one independently free complex entry:
\[
 A(z)=\begin{pmatrix}0&z&0\\1&0&0\\0&0&1+\ii\end{pmatrix},
 \qquad B=\begin{pmatrix}0\\1\\1\end{pmatrix},\qquad z\in\C.
\]
Write \(a=1+\ii\). With columns numbered as in \([A-\lambda I\ B]\),
the only nonempty free-row set is \(F_2=\{1\}\), and
\[
 P(\lambda)=\begin{pmatrix}
 -\lambda&0&0&0\\1&-\lambda&0&1\\0&0&a-\lambda&1
 \end{pmatrix}.
\]
The following steps give the symbolic phase, the exceptional tests, and the
actual completions.

\emph{Symbolic pruning.}
Start with \(S_0=\{1,2,3\}\). Then \(J(S_0)=\{1,3,4\}\) and
\[
 H_{S_0}(\lambda)=
 \begin{pmatrix}-\lambda&0&0\\1&0&1\\0&a-\lambda&1\end{pmatrix},
 \qquad \det H_{S_0}(\lambda)=\lambda(a-\lambda).
\]
Its left kernel over \(\Q(\ii)(\lambda)\) is zero, so all three coordinates
are deleted. Taking this determinant as a denominator-clearing certificate
for each deleted coordinate gives \(D(\lambda)=[\lambda(a-\lambda)]^3\).
Its square-free part has the two linear factors \(\lambda\) and
\(\lambda-a\), so only \(0\) and \(a\) need to be tested.

\emph{The exceptional value \(\lambda=0\).}
The left kernel of \(H_{S_0}(0)\) is \(\operatorname{span}\{(1,0,0)\}\),
giving \(S_1=\{1\}\). Since \(F_2\cap S_1\ne\varnothing\),
\(J(S_1)=\{1,3,4\}\) and \(H_{S_1}(0)=(0,0,0)\).
The support is now a nonempty fixed point. Extend its kernel vector to
\(w_0=(1,0,0)\). The omitted column equation is \(z=0\), which yields
\(w_0A(0)=0\) and \(w_0B=0\).

\emph{The exceptional value \(\lambda=a\).}
Here the left-kernel equations are
\(-av_1+v_2=0\) and \(v_2+v_3=0\).
Thus \(L_{S_0}=\operatorname{span}\{(1,a,-a)\}\); all three coordinates
are nonzero, and \(S_0\) is already a fixed point.
For \(w_a=(1,a,-a)\), the remaining column equation reads
\[
 z-a^2=0,\qquad\text{so}\qquad z=(1+\ii)^2=2\ii.
\]
Direct multiplication gives \(w_aA(2\ii)=a w_a\) and \(w_aB=0\).

The algorithm therefore rejects robust controllability. It may stop after
the first successful exceptional test; both are shown to exhibit the two
possible support patterns. As an independent check,
\[
 \det[\,B\ \ A(z)B\ \ A(z)^2B\,]=z(z-2\ii).
\]
Thus \(z=0\) and \(z=2\ii\) are exactly the uncontrollable completions;
every other complex value gives a controllable pair. This example shows why
symbolic pruning must be followed by exceptional-parameter tests and how a
surviving support determines a numerical completion.
\end{example}

Lemma~\ref{lem:augmentation} also shows that the general complex problem and the
restriction with fixed \(B\) and uncertainty only in \(A\) are polynomial-time
equivalent. Hence the latter restriction is in \(\mathsf P\) as well.

\section{Structured distance interpretation and open questions}\label{sec:discussion}

The three results concern the same pencil and the same target set
\(\mathcal U\) in \eqref{eq:badset}. The scalar domain determines which column
equations can be satisfied. For real completions, the spectral parameter and the
left null vector remain complex. One real unknown therefore has to satisfy both
parts of a complex equation; the reductions use these two conditions to encode
Boolean values or inversion. For unrestricted complex completions, one nonzero
coefficient suffices to solve a column equation. What remains is exact linear
algebra on the supports that survive pruning.

\subsection{Computing a real structured controllability radius}

Let \((A_c,B_c)\) be a nominal real pair and let \(\mathcal E\) be the real
linear space of perturbations supported on prescribed individual entries.
For either the Frobenius norm or the matrix spectral norm, define
\begin{equation}\label{eq:radius}
 r_{\mathcal E}(A_c,B_c)
 =\inf\{\|[\Delta A\ \Delta B]\|:
       (\Delta A,\Delta B)\in\mathcal E,
       (A_c+\Delta A,B_c+\Delta B)\in\mathcal U\},
\end{equation}
with the infimum of the empty set defined as \(+\infty\).

\begin{corollary}\label{cor:radius}
For either norm, deciding whether \(r_{\mathcal E}(A_c,B_c)\leq R\), with
rational input and rational \(R>0\), is NP-hard. Hence computing the real
structured controllability radius exactly is NP-hard. This holds with a
controllable nominal pair, a fixed rotation-block state matrix, and at most
one independently perturbable entry per input column.
\end{corollary}
\begin{proof}
Use the family of Theorem~\ref{thm:realhard} with \(p\geq1\), and choose
\(A_c=A_\star\) and \(B_c=G_\Phi\) with every \(\eta_j=\xi_j=2\).
Let \(\mathcal E\) allow changes only in these \(2p\) entries.
The nominal pair is controllable: an uncontrollable completion would force
every \(\eta_j\) to belong to \(\{0,1\}\) by \eqref{eq:booleandeduced}.
If \(\Phi\) is satisfiable, its Boolean completion has
\(\eta_j=\theta_j\), \(\xi_j=\theta_j-1\), and therefore
\[
 \|\Delta B\|_F^2
 =\sum_{j=1}^p\bigl[(\theta_j-2)^2+(\theta_j-3)^2\bigr]
 \leq13p.
\]
Since \(\|\Delta B\|_2\leq\|\Delta B\|_F\leq\sqrt{13p}\leq4p\),
the radius in either norm is at most the rational threshold \(R=4p\).
If \(\Phi\) is unsatisfiable, no supported real perturbation can destroy
controllability, so the radius is \(+\infty\). Thus
\(\Phi\in\SAT\) if and only if \(r_{\mathcal E}(A_c,B_c)\leq4p\).
All matrices, masks, and the threshold have polynomial encoding length.
\end{proof}

This reduction establishes hardness already for independent entrywise
perturbations, within the structured-radius setting of \cite{zhangradius}.
It uses instances whose radius may be infinite; it does not establish a
hardness result under a promise of a finite radius or for approximation to a
prescribed relative accuracy.

\subsection{Bounded perturbations and open questions}

The interval result also has a direct distance interpretation. Write a box as
\(\theta_j=\theta_j^c+r_j\delta_j\), where \(r_j>0\) for each nondegenerate
interval and \(|\delta_j|\leq1\); degenerate intervals are fixed entries.
Then failure of robust controllability is equivalent to an admissible structured
perturbation with weighted maximum-entry norm at most one that reaches
\(\mathcal U\). The set \(\mathcal U\) is closed, since it is also the set on
which all \(n\times n\) minors of
\([B\ AB\ \cdots\ A^{n-1}B]\) vanish. In the finite-dimensional perturbation
space, the corresponding weighted norm is coercive, so a finite distance to this
closed target is attained. Thus the interval theorem gives a hardness result for
an exact threshold question in this structured distance model. It does not address
the approximation complexity of a spectral- or Frobenius-norm radius.

For the unbounded complex model, the algorithm only determines whether the
coordinate affine family intersects \(\mathcal U\). Bounds on the entries would
invalidate the step that solves a column equation with an arbitrary complex scalar.
Likewise, sharing a parameter between positions would couple these choices. Both
restrictions lie outside the polynomial-time result.

Two questions remain. First, the unrestricted-real problem lies between coNP-hardness
and membership in \(\operatorname{co}\exists\R\); the present reductions do not
determine its exact complexity. Second, the complex algorithm is designed for
exact computation. A practical implementation would need to exploit sparsity and
control the cost of algebraic factorization. Floating-point rank decisions near an
exceptional parameter require additional analysis, since a generic-rank test can
miss precisely the completion that invalidates robustness.

\end{document}